\documentclass[11pt]{article}
\usepackage{amsmath,amssymb,amsthm}
\usepackage{enumitem}
\usepackage{booktabs}
\usepackage{geometry}
\usepackage{hyperref}
\usepackage{here}
\newtheorem{theorem}{Theorem}
\newtheorem{lemma}[theorem]{Lemma}
\newtheorem{corollary}[theorem]{Corollary}

\newtheorem{example}[theorem]{Example}

\newtheorem*{perronthm}{Perron--Frobenius Theorem}
\theoremstyle{definition}
\newtheorem{definition}[theorem]{Definition}
\newtheorem*{perrondef}{Definition}
\theoremstyle{remark}
\newtheorem{remark}[theorem]{Remark}

\newcommand{\N}{\mathbb{N}}
\newcommand{\Z}{\mathbb{Z}}
\newcommand{\alphab}{\mathcal{A}}          % the ten-letter alphabet
\newcommand{\one}{\mathbf{1}}              % column of ones
\newcommand{\tr}{\mathsf{T}}               % transpose
\newcommand{\colvec}[1]{\mathbf{e}_{#1}}   % unit column at letter #1
\newcommand{\step}[1]{\par\medskip\noindent\textbf{#1.}\enspace}
\newcommand{\arxiv}[1]{\href{https://arxiv.org/abs/#1}{arXiv:#1}}

\title{A Wythoff variant with a Salem slope}
\author{Aoi Murakami and Ryohei Miyadera}
\date{}

\begin{document}
\maketitle

\begin{abstract}
We study a variant of Wythoff's game in which a player may also
remove $k+1$ stones from an even pile and $k$ from an odd pile for
any positive even integer $k$. This new move was proposed by the first author
of this paper.We construct the P-positions
$(A_n,B_n)$ with $A_n\le B_n$ by a parity test that determines
which odd integers to omit from the sequence of differences
$B_n-A_n$. Each omission adds one gap of size $1$ to a block
of gaps between successive smaller coordinates.
In the classical game, the gaps between consecutive positive
terms of the lower Wythoff sequence form the Fibonacci word
over the alphabet $\{1,2\}$. In our variant, we obtain the
corresponding gap sequence by coding a word generated by a
substitution on ten letters. We prove that the expansion factor
of this substitution is the limiting ratio of the two coordinates.
In particular, $B_n/A_n$ tends to the Salem number
$\mu=1.7220838\ldots$ with minimal polynomial
$t^4-t^3-t^2-t+1$.
\end{abstract}

\section{Introduction}\label{sec:intro}

In Wythoff's game \cite{Wythoff}, a player removes any positive number of
stones from one pile or the same positive number from both piles. The
player who makes the last move wins. With the smaller coordinate written
first, the losing positions (P-positions) are
\[
  (\lfloor n\phi\rfloor,\lfloor n\phi^2\rfloor),\qquad
  \phi=\frac{1+\sqrt5}{2},\qquad n\ge0.
\]
The difference between the coordinates is exactly $n$, and the
ratio of the larger coordinate to the smaller one tends to $\phi$.
The gaps between successive smaller coordinates take the values $1$
and $2$ and are closely related to the Fibonacci word.

We allow an additional move. For any positive even $k$, a player
may remove $k+1$ stones from an even pile and $k$ from an odd pile.
For $k=2$ this connects two classical P-positions, $(11,18)$ and
$(9,15)$. In the new game $(9,15)$ remains a P-position, but the next
one is $(11,19)$. Which differences must we skip, and what is the
limiting ratio of the coordinates?

Fraenkel \cite{Fraenkel82} studied generalized diagonal moves, and
Duch\^ene, Fraenkel, Nowakowski and Rigo \cite{DFNR10} characterized
additional moves that preserve the classical P-positions. Other variants
alter finitely many outcomes \cite{HST24} or change the terminal set
\cite{KMM-T,KMM-JIS,RR26}. Larsson, Hegarty and Fraenkel \cite{LHF11}
realized complementary homogeneous Beatty sequences as solutions of
invariant games. Duch\^ene, Parreau and Rigo \cite{DPR17} studied the
associated decision problem. For three-pile games, Duch\^ene and Rigo
\cite{DR08a,DR08b} used Tribonacci and generalized Tribonacci words
with cubic Pisot expansion factors to describe P-positions.

Let $(A_n,B_n)$ be the P-positions of our game with $A_n\le B_n$,
listed in increasing order of $A_n$, starting with $(0,0)$.
Theorem~\ref{thm:P} justifies a parity test for deciding when
to skip a difference. Its proof also provides a winning move
from every N-position. Each skip replaces a block $12$ in the
sequence of gaps $A_{n+1}-A_n$ with $112$.
In Sections~\ref{sec:selfgen} and~\ref{sec:subst}, we use
this observation to construct a substitution on ten letters
that generates the gap sequence (Theorem~\ref{thm:subst}).

Counting the positive $A$-values below $B_n$ connects the limiting
ratio to the Perron eigenvalue $\mu$ of the substitution matrix.
Theorem~\ref{thm:slope} gives
\[
 \lim_{n\to\infty}\frac{B_n}{A_n}=\mu,\qquad
 \mu^4-\mu^3-\mu^2-\mu+1=0,\qquad \mu>1.
\]

In classical Wythoff's game, the gap sequence is essentially
the Fibonacci word, which is generated by a substitution on
the two letters $1$ and $2$. In our variant, the substitution
on ten letters encodes both the gaps and the locations of
the skipped differences. A key step in the proof is to verify
that the information encoded by these letters agrees with
the parity test at every position. This additional structure
makes the analysis considerably more involved and is one of
the main features of our variant.

\section{The game and its P-positions}\label{sec:game}

Write $\N=\{1,2,\ldots\}$. A position is an ordered pair
$(x,y)\in\Z_{\ge0}^2$. Each move must leave both coordinates
nonnegative. The four types of moves are
\begin{enumerate}
\item $(x,y)\longmapsto(x-t,y)$ or $(x,y-t)$ for $t\in\N$,
\item $(x,y)\longmapsto(x-t,y-t)$ for $t\in\N$,
\item $(x,y)\longmapsto(x-k-1,y-k)$ if $x$ is even and $y$ is odd,
\item $(x,y)\longmapsto(x-k,y-k-1)$ if $x$ is odd and $y$ is even.
\end{enumerate}
In types~3 and~4, $k$ is a positive even integer. We call type~1 a
Nim move, type~2 a diagonal move, and types~3 and~4 square moves.
The rules are symmetric in the piles. Every move decreases $x+y$,
and $(0,0)$ is the unique terminal position. The last player to move wins.

\begin{definition}\label{def:PN}
A \emph{P-position} is a losing position for the player about to move.
An \emph{N-position} is a winning position for that player.
\end{definition}

\begin{lemma}[P-position criterion {\cite{ANW,Siegel}}]\label{lem:criterion}
Suppose $(0,0)\in S$, no move joins two members of $S$, and every
position outside $S$ has a move into $S$. Then $S$ is the set of
P-positions.
\end{lemma}
\begin{proof}
Induct on $x+y$, starting with the losing position $(0,0)$. By
induction, every move from $S$ leads to an N-position, while a player
outside $S$ can move to a P-position in $S$.
\end{proof}

\begin{definition}[Skipping a difference]\label{def:skip}
Set $A_0=B_0=m_0=0$. At step $j\ge1$ let
\[
 A_j=\min\bigl(\N\setminus\{A_i,B_i:1\le i<j\}\bigr),
 \qquad h=m_{j-1}+1 .
\]
Thus $A_j$ is the least unused positive integer (the positive mex). Set
\begin{equation}\label{eq:skip}
 m_j=\begin{cases}
 h+1,&\text{if $h$, $A_{j-1}$ and $A_j$ are all odd},\\
 h,&\text{otherwise},
 \end{cases}
 \qquad B_j=A_j+m_j.
\end{equation}
In the first case we say that $h$ is \emph{skipped}.
\end{definition}

\noindent
The first pairs and differences are
\[
\begin{array}{@{}l*{14}{r}@{}}
\toprule
j   &0&1&2&3&4&5&6&7&8&9&10&11&12&13\\ \midrule
A_j &0&1&3&4&6&8&9&11&12&14&16&17&18&20\\
B_j &0&2&5&7&10&13&15&19&21&24&27&29&31&34\\
m_j &0&1&2&3&4&5&6&8&9&10&11&12&13&14\\
\bottomrule
\end{array}
\]
At step $7$ the candidate $h=7$ and the two smaller coordinates $9,11$
are odd. Thus $(11,19)$ is selected. The first seven skipped
differences are $7,17,33,39,45,61,63$.

\begin{lemma}[Complementarity and gap bounds]\label{lem:basic}
The sequences $(A_j)$ and $(B_j)$, $j\ge1$, partition the positive
integers. For $j\ge1$,
\[
 A_j-A_{j-1}\in\{1,2\},\qquad B_j-B_{j-1}\ge2,\qquad
 m_j-m_{j-1}\in\{1,2\}.
\]
Only odd differences can be skipped.
\end{lemma}

\begin{proof}
After choosing $A_j$, every positive integer up to $A_j$ has been
used, so $A_{j+1}>A_j$. The assertions about $m_j$ follow from
\eqref{eq:skip}. In particular,
\[
 B_j-B_{j-1}=(A_j-A_{j-1})+(m_j-m_{j-1})\ge2.
\]
Thus $A_j$ is new by definition and $B_j>A_j$ exceeds all earlier
coordinates. Since $A_j\ge j$, each positive integer eventually lies
below a positive mex and so must have occurred. Finally, a gap of
at least $3$ between successive $A$-values would force two
consecutive integers to be $B$-values, contrary to their spacing.
\end{proof}

\begin{remark}[Where a missing difference lies]\label{remarkskip}
For each positive integer $\delta$ absent from $(m_j)$, strict increase
and unboundedness give a unique $i$ with $m_i<\delta<m_{i+1}$. By
Lemma~\ref{lem:basic} and \eqref{eq:skip},
\begin{equation}\label{eq:bracket}
 m_i=\delta-1,\qquad m_{i+1}=\delta+1,\qquad
 \delta,\ A_i,\ A_{i+1}\text{ are odd}.
\end{equation}
This explains the parity test. If we used $\delta$ at step $i+1$,
the candidate pair $(A_{i+1},A_{i+1}+\delta)$ would have an odd
first pile and an even second pile. Since $A_{i+1}-A_i=2$, a move
of type~4 with $k=2$ would take it directly to $(A_i,B_i)$.

Two successive \emph{steps} can both skip an integer. For example,
$(m_{55},m_{56},m_{57})=(60,62,64)$ skips $61$ and $63$.
\end{remark}

\begin{theorem}[P-positions]\label{thm:P}
For the sequences in Definition~\ref{def:skip}, the set of P-positions is
\[
 S=\{(A_j,B_j),(B_j,A_j):j\ge0\}.
\]
\end{theorem}

\begin{proof}
\emph{No move joins two positions of $S$.}
By symmetry consider $(A_j,B_j)$ with $j\ge1$. A Nim move preserves
one coordinate. By complementarity, a positive integer in a specified
coordinate determines the other coordinate of a member of $S$ uniquely.
A diagonal move preserves the signed difference $y-x=m_j$, which also
determines $(A_j,B_j)$ uniquely in $S$.

A square move changes $y-x$ by $1$ or $-1$, so the new signed
difference is nonnegative. If the target belongs to $S$, it must be
$(A_i,B_i)$ with $i<j$, since the first coordinate decreases. Hence
$m_i<m_j$, and only type~4 is possible. It gives
\[
 m_i=m_j-1,\quad i=j-1,\quad A_i=A_j-k .
\]
Here the index equality follows from strict increase of the integer
sequence $(m_j)$. Type~4 requires $A_j$ odd and $B_j$ even. Thus $m_j$
is odd, and $A_i$ is odd because $k$ is even. At step $j$ the candidate
$m_i+1=m_j$ would have been skipped by \eqref{eq:skip}, a contradiction.

\step{Every position outside $S$ has a move into $S$}
By symmetry suppose $x\le y$. If $x=0$ or $x=y$, one can reach
$(0,0)$ in one move. Assume $0<x<y$. If $x=B_j$, reduce $y$ to $A_j$.
If $x=A_j$ and $y>B_j$, reduce $y$ to $B_j$. Equality $y=B_j$ in this
last case would put the position in $S$.

The only case left is $x=A_j$ and $x<y<B_j$. Write $\delta=y-x$,
so $0<\delta<m_j$. If $\delta=m_i$, then $i<j$. Removing $x-A_i$
from both piles reaches $(A_i,B_i)$. Otherwise use \eqref{eq:bracket}.
Since $m_{i+1}\le m_j$, we have $x\ge A_{i+1}>A_i$. The piles have
opposite parities because $\delta$ is odd.
\begin{itemize}
\item If $x$ is odd, then $k=x-A_i$ is positive and even, hence at
least $2$. A move of type~4 gives
\[
 (x-k,y-k-1)=(A_i,A_i+\delta-1)=(A_i,B_i).
\]
\item If $x$ is even, $r=x-A_{i+1}$ is positive and odd.
For $r=1$, the choice $k=r-1$ would give $k=0$,
which is excluded. However, since
$y=A_{i+1}+\delta+1=B_{i+1}$,
a Nim move reducing $x$ by one gives
$(A_{i+1},B_{i+1})$.
For $r\ge3$, put $k=r-1$. This is even and at least $2$, and a move
of type~3 gives
\[
 (x-k-1,y-k)=(A_{i+1},A_{i+1}+\delta+1)=(A_{i+1},B_{i+1}).
\]
\end{itemize}
Since $(0,0)\in S$, Lemma~\ref{lem:criterion} completes the proof.
\end{proof}

\section{A self-generating rule for gaps}\label{sec:selfgen}

For $n\ge0$ put
\[
 d_n=A_{n+1}-A_n,\qquad f_n=m_{n+1}-m_n-1,\qquad
 s_n=\sum_{\ell=0}^{n-1}f_\ell .
\]
Thus $d_n\in\{1,2\}$, and $f_n\in\{0,1\}$ records whether the
construction skips $m_n+1$ at step $n+1$. We say that the gap at index
$n$ is \emph{marked} if $f_n=1$. Our indexing gives $d_0=1$ and $f_0=0$.
Summing the increments gives
\begin{equation}\label{eq:coords}
 A_n=\sum_{\ell=0}^{n-1}d_\ell,\qquad
 m_n=n+s_n,\qquad B_n=A_n+n+s_n .
\end{equation}

\begin{lemma}[Marking rule]\label{lem:mark}
For each $n\ge0$,
\[
 f_n=1\quad\Longleftrightarrow\quad
 d_n=2,\quad A_n\text{ is odd},\quad n+s_n\text{ is even}.
\]
\end{lemma}
\begin{proof}
By \eqref{eq:skip}, a mark occurs exactly when $m_n+1$, $A_n$ and
$A_{n+1}$ are odd. The first condition is equivalent to $n+s_n$ being
even. Since $A_{n+1}=A_n+d_n$ and $d_n\in\{1,2\}$, the last two
conditions together are equivalent to $A_n$ being odd and $d_n=2$.
\end{proof}

Consider the integers strictly between successive $B$-values. All
are $A$-values. The gap starting at the last of them crosses the
right endpoint of the interval and therefore has size $2$.

\begin{lemma}[The output block of a gap]\label{lem:block}
Put $c_n=d_n+f_n$ and $p(n)=1+A_n+s_n$. Then
\begin{equation}\label{eq:length}
 B_{n+1}-B_n=c_n+1,\qquad p(n+1)-p(n)=c_n .
\end{equation}
The integers strictly between $B_n$ and $B_{n+1}$ are
$A_{p(n)},A_{p(n)+1},\ldots,A_{p(n)+c_n-1}$, in this order. The gaps
starting at these integers form the word
\[
 d_{p(n)}d_{p(n)+1}\cdots d_{p(n)+c_n-1}=1^{c_n-1}2 ,
\]
where $1^r$ means $r$ copies of the symbol $1$, with $1^0$ the empty word.
\end{lemma}

\begin{proof}
Both identities in \eqref{eq:length} follow from \eqref{eq:coords}.
Exactly $n$ of the positive integers up to $B_n$ are $B$-values.
By Lemma~\ref{lem:basic} the other $B_n-n=A_n+s_n$ are $A$-values.
Consequently the $c_n$ interior integers have consecutive $A$-indices
starting at $B_n-n+1=p(n)$. This also holds for $n=0$, when the count
up to $B_0=0$ is zero.

The first $c_n-1$ gaps are internal and equal $1$. The last one
runs from $B_{n+1}-1$ to $B_{n+1}+1$ by Lemma~\ref{lem:basic},
so it equals $2$.
\end{proof}

For the three possible inputs define $\beta(d,f)=1^{d+f-1}2$, so that
\begin{equation}\label{eq:beta}
 \beta(1,0)=2,\qquad \beta(2,0)=12,\qquad \beta(2,1)=112.
\end{equation}
Juxtaposition denotes concatenation. In particular, $12$ is the word
consisting of $1$ followed by $2$. The unmarked rules give the Fibonacci
substitution $1\mapsto2$, $2\mapsto12$. A mark adds one leading $1$ to the image of a $2$.
Since $p(0)=1$ and $p(n+1)=p(n)+c_n$, the blocks in
Lemma~\ref{lem:block} cover all indices from $1$ onwards without overlap.
Hence
\begin{equation}\label{eq:selfgen}
 d_1d_2d_3\cdots=\beta(d_0,f_0)\,\beta(d_1,f_1)\,\beta(d_2,f_2)\cdots .
\end{equation}

\begin{corollary}[Existence and uniqueness]\label{cor:unique}
The initial gap $d_0=1$, the marking rule of Lemma~\ref{lem:mark}
and the block identity \eqref{eq:selfgen} determine a unique sequence
of pairs $(d_n,f_n)_{n\ge0}$. In this assertion $A_n$ and $s_n$ are
the sums of the earlier gaps and marks.
\end{corollary}
\begin{proof}
Start with $d_0=1$. Before stage $n$ we have written
$1+\sum_{\ell=0}^{n-1}(d_\ell+f_\ell)=p(n)\ge n+1$ letters.
Thus $d_n$ is available. The earlier sums and $d_n$ determine $f_n$,
so we must append $\beta(d_n,f_n)$. Each block is nonempty, and the
procedure continues uniquely by induction.
\end{proof}

\begin{example}[The first marked block]\label{ex:blocks}
The first seven stages of the procedure are as follows. The column
$p(n)$ gives the index at which the new block starts.
\[
\begin{array}{@{}rrrrrrc@{}}
\toprule
 n&A_n&m_n&d_n&f_n&p(n)&\beta(d_n,f_n)\\
\midrule
0&0&0&1&0&1&2\\
1&1&1&2&0&2&12\\
2&3&2&1&0&4&2\\
3&4&3&2&0&5&12\\
4&6&4&2&0&7&12\\
5&8&5&1&0&9&2\\
6&9&6&2&1&10&112\\
\bottomrule
\end{array}
\]
Starting with $d_0$, the word therefore begins
\[
 1\,|\,2\,|\,12\,|\,2\,|\,12\,|\,12\,|\,2\,|\,112\,|\,\cdots .
\]
The bars separate the initial gap and the successive output blocks.
The mark $f_6=1$ records the skip of $7$ at step $7$. The three integers between
$B_6=15$ and $B_7=19$ are $A_{10}=16$, $A_{11}=17$ and $A_{12}=18$.
The next smaller coordinate is $A_{13}=20$, giving
$d_{10}d_{11}d_{12}=112$.
\end{example}

\section{A substitution on ten letters}\label{sec:subst}

A substitution replaces each letter by a nonempty word and acts on
words by concatenation. The gap $2$ alone does not determine whether
its output is $12$ or $112$. To retain the information needed for this
choice, use the ordered alphabet
\[
 \alphab=(a,b,c,d,A,B,C,D,E,F).
\]
An unsubscripted $A$ or $B$ denotes a letter. Define the substitution
$\tau$ and two letter maps $g$ and $h$ by Table~\ref{tab:tau}. The
map $g$ gives the gap, while $h$ indicates a mark. Extend $g$ to words
by concatenation.

\begin{table}[htb]
\centering
\caption{Images, gaps and marks. Only $E$ and $F$ carry marks.}\label{tab:tau}
\begin{tabular}{@{}lcccccccccc@{}}
\toprule
$x$ & $a$ & $b$ & $c$ & $d$ & $A$ & $B$ & $C$ & $D$ & $E$ & $F$\\
\midrule
$\tau(x)$ & $E$ & $A$ & $B$ & $F$ & $bC$ & $aD$ & $bF$ & $cB$ & $adA$ & $bcB$\\
$g(x)$ & 1 & 1 & 1 & 1 & 2 & 2 & 2 & 2 & 2 & 2\\
$h(x)$ & 0 & 0 & 0 & 0 & 0 & 0 & 0 & 0 & 1 & 1\\
\bottomrule
\end{tabular}
\end{table}

\begin{theorem}[Substitution rule]\label{thm:subst}
Let
\begin{equation}\label{eq:w}
 w=w_1w_2\cdots=A\,\tau(A)\,\tau^2(A)\,\tau^3(A)\cdots .
\end{equation}
For all $n\ge1$ we have $d_n=g(w_n)$ and $f_n=h(w_n)$.
\end{theorem}

\noindent
We defer the proof of Theorem~\ref{thm:subst} to
Section~\ref{sec:verification} (page~\pageref{sec:verification}).

\begin{example}[Reading gaps and marks from $w$]\label{ex:read-gaps}
Starting with $A$, we obtain
$\tau(A)=bC$, $\tau^2(A)=\tau(b)\tau(C)=AbF$ and
$\tau^3(A)=\tau(A)\tau(b)\tau(F)=bCAbcB$.
Thus \eqref{eq:w} gives
\[
 w=A\,|\,bC\,|\,AbF\,|\,bCAbcB\,|\,\cdots .
\]
The initial pair $(d_0,f_0)=(1,0)$ is given separately, so $w_1=A$
gives $(d_1,f_1)$. Read down each column, applying $g$ and $h$ to
the same letter $w_n$.
\[
\setlength{\arraycolsep}{6.5pt}
\begin{array}{@{}l@{\qquad}c@{\quad}cc@{\quad}ccc@{\quad}cccccc@{}}
\toprule
 n           &1&2&3&4&5&6&7&8&9&10&11&12\\
 w_n         &A&b&C&A&b&F&b&C&A&b&c&B\\
\midrule
 d_n=g(w_n)  &2&1&2&2&1&2&1&2&2&1&1&2\\
 f_n=h(w_n)  &0&0&0&0&0&1&0&0&0&0&0&0\\
\bottomrule
\end{array}
\]
For example, $d_1=g(A)=2$, $d_2=g(b)=1$ and $d_3=g(C)=2$.
The capital $B$ at position $12$ gives $d_{12}=g(B)=2$.
Both $A$ and $F$ give a gap of $2$, but $f_1=h(A)=0$ and $f_6=h(F)=1$.
Indeed,
\[
 d_6=A_7-A_6=11-9=2,\qquad f_6=m_7-m_6-1=8-6-1=1.
\]
The mark at position $6$ records the skip of $7$ at step $7$.
\end{example}

Removing the initial $A$ leaves $\tau(w)$. Thus
\begin{equation}\label{eq:shift}
 w=A\,\tau(w)=A\,\tau(w_1)\,\tau(w_2)\,\tau(w_3)\cdots .
\end{equation}
For example, the letter $C$ at position $3$ writes $bF$ at positions
$5,6$. Reading this $F$ writes $bcB$ at positions $10,11,12$.
Its gap word is $112$, as in Example~\ref{ex:blocks}.

\subsection{The block identity}
Define candidate sequences by
\[
 (\widehat d_0,\widehat f_0)=(1,0),\qquad
 (\widehat d_n,\widehat f_n)=(g(w_n),h(w_n))\quad(n\ge1).
\]
By Corollary~\ref{cor:unique}, to prove Theorem~\ref{thm:subst} it
suffices to verify two conditions for these candidate sequences.
The following lemma establishes the block identity \eqref{eq:selfgen}.
We verify the marking rule of Lemma~\ref{lem:mark} in
Sections~\ref{sec:parity}--\ref{sec:verification}.

\begin{lemma}\label{lem:images}
The candidate sequences satisfy \eqref{eq:selfgen}.
\end{lemma}
\begin{proof}
Consider first the letter $x=A$. By Table~\ref{tab:tau} and
\eqref{eq:beta}, we have
\[
\begin{aligned}
 g(\tau(A)) &= g(bC)=g(b)g(C)=12,\\
 \beta(g(A),h(A)) &= \beta(2,0)=12.
\end{aligned}
\]
Thus $g(\tau(A))=\beta(g(A),h(A))$. The length of the image is
\[
 |\tau(A)|=|bC|=2=2+0=g(A)+h(A).
\]

The same calculation works for all ten letters. Indeed, each image
ends in a capital. The number of lower-case letters preceding it is
zero for $a,b,c,d$, one for $A,B,C,D$ and two for $E,F$.
By Table~\ref{tab:tau}, this number is $g(x)+h(x)-1$ in each case.
Since $g$ sends each lower-case letter to $1$ and each capital to $2$,
we obtain, for every $x\in\alphab$,
\begin{equation}\label{eq:local}
 g(\tau(x))=1^{g(x)+h(x)-1}2=\beta(g(x),h(x)),\qquad
 |\tau(x)|=g(x)+h(x).
\end{equation}

In \eqref{eq:shift}, the initial $A$ supplies the block for index $0$,
and its image $\tau(w_1)=\tau(A)$ supplies the block for index $1$.
Indeed,
\[
 g(A)=2=\beta(1,0),\qquad g(\tau(w_1))=12=\beta(2,0).
\]
Applying $g$ to \eqref{eq:shift} and using \eqref{eq:local} gives
\[
\begin{aligned}
 \widehat d_1\widehat d_2\widehat d_3\cdots
 &=g(w_1)g(w_2)g(w_3)\cdots\\
 &=g(A)\,g(\tau(w_1))\,g(\tau(w_2))\cdots\\
 &=\beta(1,0)\,\beta(g(w_1),h(w_1))\,\beta(g(w_2),h(w_2))\cdots\\
 &=\beta(\widehat d_0,\widehat f_0)\,
   \beta(\widehat d_1,\widehat f_1)\,
   \beta(\widehat d_2,\widehat f_2)\cdots .
\end{aligned}
\]
This is precisely \eqref{eq:selfgen} for the candidate sequences.
\end{proof}

\begin{remark}[What remains to be proved]\label{rem:marks}
A block of gaps in \eqref{eq:selfgen} does not by itself tell us
whether its final $2$ is marked. For example, \eqref{eq:shift} gives
\[
\begin{aligned}
 w_2w_3&=\tau(A)=bC, & g(bC)&=12, & \widehat f_3&=h(C)=0,\\
 w_5w_6&=\tau(C)=bF, & g(bF)&=12, & \widehat f_6&=h(F)=1.
\end{aligned}
\]
In Section~\ref{sec:selfgen}, Lemma~\ref{lem:mark} determines $f_m$
from $d_m$ and the earlier gaps and marks. Here $w_m$ determines both
$\widehat d_m$ and $\widehat f_m$. The substitution thus fixes the
positions of $E$ and $F$. In Sections~\ref{sec:parity}--\ref{sec:verification}
we prove that these are precisely the positions selected by the marking rule.
\end{remark}

\subsection{Parities before a letter and before a block}\label{sec:parity}
The first letter of $w$ is $A$, and its image is $\tau(A)=bC$.
There are two different places to look in the word $w$.
\[
\begin{array}{c@{\quad}ccccccc}
 \text{Position}&1&2&3&4&5&6&\cdots\\
 \text{Letter}&A&b&C&A&b&F&\cdots\\
 \cmidrule(lr){3-4}
 &&\multicolumn{2}{c}{\tau(A)}
\end{array}
\]
The first $A$ is at position $1$. The block $bC$ begins at position
$2$, just after this $A$. The pair before the letter is $R_1=(1,1)$.
The pair before its image is $R_2=(1,0)$. We derive both below.

\step{The two integers that we keep track of}
Recall from \eqref{eq:coords} that $A_n$ is the sum of the first $n$
gaps and $m_n$ is the sum of the first $n$ increments $1+f_j$.
Using the candidate gaps and marks of Section~4.1, form the analogous sums
\[
 U_n=\sum_{j=0}^{n-1}\widehat d_j,\qquad
 V_n=\sum_{j=0}^{n-1}(1+\widehat f_j)
     =n+\sum_{j=0}^{n-1}\widehat f_j .
\]
Thus $U_n$ represents the smaller pile and $V_n$ represents the
\emph{difference} between the piles. The larger pile would be $U_n+V_n$.
We will prove that $U_n=A_n$ and $V_n=m_n$ by verifying the marking rule.

For $n\ge1$, write
\[
 R_n=(U_n\bmod 2,\ V_n\bmod 2).
\]
The digit $1$ means odd and $0$ means even. For example, $(9,6)$
gives $(1,0)$, although the corresponding piles $9$ and $15$ are both
odd. Since both sums stop at $n-1$, $R_n$ is the pair \emph{before}
we read $w_n$. The pair after that letter is $R_{n+1}$.

\step{Why the first block begins at $(1,0)$}
The initial gap and mark have index $0$ and are $(1,0)$. They give
\[
 (U_1,V_1)=(\widehat d_0,1+\widehat f_0)=(1,1),
 \qquad R_1=(1,1).
\]
Now read $w_1=A$. Table~\ref{tab:tau} gives $g(A)=2$ and $h(A)=0$.
Thus
\[
 (U_2,V_2)=(1,1)+(2,1+0)=(3,2),\qquad R_2=(1,0).
\]
This is the pair just before $w_2=b$, the first letter of $bC$.
The initial $(1,0)$ for the \emph{gap and mark} and the resulting
$(1,0)$ for the \emph{two parities} have different meanings.

\step{What remains to prove}
By Lemma~\ref{lem:mark}, a gap of size $2$ is marked when the smaller
coordinate is odd and the difference is even. In our new notation the
test for a mark at $n\ge1$ is therefore
\[
 \text{gap }g(w_n)=2\qquad\text{and}\qquad R_n=(1,0).
\]
We must show that this test selects exactly the letters $E$ and $F$.

\subsection{Following the word one letter at a time}\label{sec:read}
For $w_n=x$ the exact update and its reduction modulo $2$ are
\begin{align*}
 (U_{n+1},V_{n+1})&=(U_n,V_n)+(g(x),1+h(x)),\\
 R_{n+1}&\equiv R_n+(g(x),1+h(x))\pmod 2 .
\end{align*}
Adding an odd number changes a parity. Adding an even number leaves
it unchanged. This gives just three rules, covering all ten letters.
\[
\begin{array}{@{}cccl@{}}
\toprule
 x&\text{Add to }(U,V)&\text{Add modulo }2&\text{Parities that change}\\
\midrule
 a,b,c,d &(1,1)&(1,1)&\text{both}\\
 A,B,C,D &(2,1)&(0,1)&\text{second only}\\
 E,F     &(2,2)&(0,0)&\text{neither}\\
\bottomrule
\end{array}
\]
In $R_n\xrightarrow{x}R_{n+1}$, the arrow means that we read the
single letter $x$. For instance, starting from $(3,2)$,
the next two letters $b,C$ give
\[
\begin{array}{@{}rccccc@{}}
 \text{Integers}&(3,2)&\xrightarrow{+(1,1)}&(4,3)&\xrightarrow{+(2,1)}&(6,4)\\[3pt]
 \text{Parities}&(1,0)&\xrightarrow{b}&(0,1)&\xrightarrow{C}&(0,0)\\
 &R_2&&R_3&&R_4
\end{array}
\]
Here the first arrow flips both digits. The second keeps the first
digit $0$ and changes the second from $1$ to $0$.

\step{The first seven letters}
Each row starts with the result of the preceding row. In particular,
the last column of row $n$ is the third column of row $n+1$.
\[
\begingroup
\renewcommand{\arraystretch}{1.27}
\begin{array}{@{}rcccccc@{}}
\toprule
 n&(U_n,V_n)&R_n&w_n&\text{Add}&(U_{n+1},V_{n+1})&R_{n+1}\\
\midrule
 1&(1,1)&(1,1)&A&(2,1)&(3,2)&(1,0)\\
 2&(3,2)&(1,0)&b&(1,1)&(4,3)&(0,1)\\
 3&(4,3)&(0,1)&C&(2,1)&(6,4)&(0,0)\\
 4&(6,4)&(0,0)&A&(2,1)&(8,5)&(0,1)\\
 5&(8,5)&(0,1)&b&(1,1)&(9,6)&(1,0)\\
 6&(9,6)&(1,0)&F&(2,2)&(11,8)&(1,0)\\
 7&(11,8)&(1,0)&b&(1,1)&(12,9)&(0,1)\\
\bottomrule
\end{array}
\endgroup
\]
The sixth row explains how the integers can change while the parities
stay the same. Reading $F$ adds $2$ to each integer. The difference
goes from $6$ to $8$, passing over $7$. The corresponding piles go from
$(9,15)$ to $(11,19)$, as in Section~\ref{sec:game}.

\step{Why both the gap and the starting pair matter}
In row $n$ of the table above, the gap is the change in the first
coordinate from $(U_n,V_n)$ to $(U_{n+1},V_{n+1})$. Thus
\[
 \widehat d_n=U_{n+1}-U_n=g(w_n).
\]
Compare rows $2$, $6$ and $7$. All three start with $R_n=(1,0)$.
In rows $2$ and $7$ we read $b$. The gaps are
\[
 \widehat d_2=U_3-U_2=4-3=1,\qquad
 \widehat d_7=U_8-U_7=12-11=1.
\]
Both gaps are unmarked since $h(b)=0$. In row $6$ we read $F$, which gives
\[
 \widehat d_6=U_7-U_6=11-9=2.
\]
This gap is marked since $h(F)=1$.

To see why the starting pair also matters, compare rows $3$ and $6$.
The letter $C$ in row $3$ also gives a gap of size $2$, since
\[
 \widehat d_3=U_4-U_3=6-4=2.
\]
Here the starting pair is $R_3=(0,1)$, and the gap is unmarked
since $h(C)=0$.

Of these four rows, only row $6$ meets both conditions of the marking
rule in Lemma~\ref{lem:mark}. The gap must be $2$, and the parity
pair $R_n$ \emph{before} reading the letter must be $(1,0)$.

The same letter can also be read from different starting pairs. Compare the two occurrences of $b$ at positions $2$ and $5$.
\[
\begin{aligned}
 R_2=(1,0)&\xrightarrow{b}(0,1)=R_3,\\
 R_5=(0,1)&\xrightarrow{b}(1,0)=R_6 .
\end{aligned}
\]
Both arrows follow the same rule of changing both digits. This is
why the letter by itself does not specify the parity before it.

\subsection{Reading the same word in blocks}\label{sec:joins}
We now group the very same letters using $w=A\,\tau(w)$.
The bars below separate images of individual letters. The initial
$A$ stands on its own.
\[
\begin{array}{@{}r@{\quad}c|cc|c|cc|cc|c|ccc@{}}
 \text{Position}&1&2&3&4&5&6&7&8&9&10&11&12\\
 \text{Letter}&A&b&C&A&b&F&b&C&A&b&c&B\\
 \text{Source}&\text{initial}&\multicolumn{2}{c|}{\tau(A)}&\tau(b)&
 \multicolumn{2}{c|}{\tau(C)}&\multicolumn{2}{c|}{\tau(A)}&
 \tau(b)&\multicolumn{3}{c}{\tau(F)}
\end{array}
\]
For example, $\tau^2(A)=\tau(bC)=A\,|\,bF$.
The three letters $AbF$ form one iterate in \eqref{eq:w} and two
successive images in \eqref{eq:shift}. Changing the grouping never
changes a parity.

\step{Where an image starts}
Let $q(n)$ be the position of the first letter of $\tau(w_n)$.
The initial $A$ uses position $1$, and each image occupies its length
in positions. Hence
\begin{equation}\label{eq:q}
 q(1)=2,\qquad q(n+1)=q(n)+|\tau(w_n)|,\qquad
 q(n)=2+\sum_{j=1}^{n-1}|\tau(w_j)|.
\end{equation}
The block $\tau(w_n)$ occupies positions $q(n)$ through $q(n+1)-1$.
Its starting pair is $R_{q(n)}$ and its ending pair is $R_{q(n+1)}$.
The latter is precisely the starting pair of the next block.
\[
\begingroup
\renewcommand{\arraystretch}{1.28}
\setlength{\arraycolsep}{4pt}
\begin{array}{@{}rcccll@{}}
\toprule
 n&w_n&R_n&\tau(w_n)&\text{Positions}&\text{Parities in the image}\\
\midrule
 1&A&(1,1)&bC&2,3&(1,0)\xrightarrow{b}(0,1)\xrightarrow{C}(0,0)\\
 2&b&(1,0)&A&4&(0,0)\xrightarrow{A}(0,1)\\
 3&C&(0,1)&bF&5,6&(0,1)\xrightarrow{b}(1,0)\xrightarrow{F}(1,0)\\
 4&A&(0,0)&bC&7,8&(1,0)\xrightarrow{b}(0,1)\xrightarrow{C}(0,0)\\
 5&b&(0,1)&A&9&(0,0)\xrightarrow{A}(0,1)\\
 6&F&(1,0)&bcB&10,11,12&(0,1)\xrightarrow{b}(1,0)\xrightarrow{c}(0,1)\xrightarrow{B}(0,0)\\
\bottomrule
\end{array}
\endgroup
\]
\step{The join between $bC$ and $A$}
Since $w_1w_2=Ab$, their images are $bC\,|\,A$. With position
numbers on the pairs, the first two rows give a single calculation
\[
 \underset{R_2}{(1,0)}
 \xrightarrow{b}\underset{R_3}{(0,1)}
 \xrightarrow{C}\underbrace{(0,0)}_{R_4}
 \xrightarrow{A}\underset{R_5}{(0,1)} .
\]
After $C$ and before $A$ we are at the same place, $R_4$. A bar
uses no position and adds nothing.

\step{Two roles of the letter $F$}
In the sixth row of the above table,
the third column gives $R_6=(1,0)$, the parity
pair immediately before we read $w_6=F$.

The image $\tau(F)=bcB$ starts at position
\[
 q(6)=2+2+1+2+2+1=10.
\]
The first pair in the last column is
$R_{10}=(0,1)$, the parity pair immediately
before we start reading $\tau(F)=bcB$.

In general, the third column gives $R_n$,
while the first pair in the last column
gives $R_{q(n)}$.

We can also get from one of these places to the other without using
the block table. Read positions $6,7,8,9$ of the original word.
\[
 \underset{R_6}{(1,0)}
 \xrightarrow{F}\underset{R_7}{(1,0)}
 \xrightarrow{b}\underset{R_8}{(0,1)}
 \xrightarrow{C}\underset{R_9}{(0,0)}
 \xrightarrow{A}\underset{R_{10}}{(0,1)} .
\]
Only now do we reach the first letter of $\tau(F)$. At position $10$
we have $(U_{10},V_{10})=(16,11)$. Reading the three letters of
$bcB$ gives
\[
 (16,11)\xrightarrow{b}(17,12)\xrightarrow{c}(18,13)
 \xrightarrow{B}(20,14).
\]
Thus $R_{13}=(0,0)$, the start of $\tau(w_7)=\tau(b)=A$.
This gives two ways of checking the same boundary.

\step{The distinction to keep in mind}
To decide if the \emph{letter} $w_n$ carries a mark, use $R_n$.
To begin reading its \emph{image} $\tau(w_n)$, use $R_{q(n)}$.
In either calculation the pair is always taken immediately before
the first letter to be read.

\subsection{Which blocks can follow each other?}\label{sec:pairs}
In the first and fourth rows of the preceding calculation, $A$ is
read with different pairs, $R_1=(1,1)$ and $R_4=(0,0)$. Yet both
copies of $bC=\tau(A)$ start at $(1,0)$. We want to prove that
\emph{every} image of $A$ starts this way, and to find a starting
pair for each of the other nine images. We first determine
which images can be consecutive.

Whenever $xy$ occurs in $w$, the blocks $\tau(x)$ and $\tau(y)$
are consecutive in \eqref{eq:shift}. Denote the two letters across
their boundary by $J(xy)$. For example,
\[
\begin{array}{@{}ccc@{}}
 xy&\tau(x)\,|\,\tau(y)&J(xy)\\
\midrule
 Ab&b\mathbf{C}\,|\,\mathbf{A}&CA\\
 bC&\mathbf{A}\,|\,\mathbf{b}F&Ab\\
 CA&b\mathbf{F}\,|\,\mathbf{b}C&Fb
\end{array}
\]
The two letters in $J(xy)$ tell us which letters meet at the join.
We calculate the parity at that join separately.

\begin{lemma}[Adjacent letters]\label{lem:pairs}
The adjacent pairs in $w$ are exactly the $19$ pairs $xy$ given
in Table~\ref{tab:pairs}.
\end{lemma}

\begin{table}[htb]
\centering
\caption{Possible next letters $y$ and the corresponding pairs
$J(xy)$, in the same order. For instance, $J(Ab)=CA$ and
$J(AB)=Ca$.}\label{tab:pairs}
\begin{tabular}{@{}ccc@{\qquad\qquad}ccc@{}}
\toprule
$x$ & $y$ & $J(xy)$ & $x$ & $y$ & $J(xy)$\\
\cmidrule(r){1-3}\cmidrule(l){4-6}
$a$&$d,D$&$EF,Ec$&$B$&$a,A$&$DE,Db$\\
$b$&$c,C,F$&$AB,Ab,Ab$&$C$&$a,A$&$FE,Fb$\\
$c$&$B$&$Ba$&$D$&$b,E$&$BA,Ba$\\
$d$&$A$&$Fb$&$E$&$c,F$&$AB,Ab$\\
$A$&$b,B$&$CA,Ca$&$F$&$b,E$&$BA,Ba$\\
\bottomrule
\end{tabular}
\end{table}

\begin{proof}
Begin with the initial pair $Ab$ and the pairs internal to the ten
images, such as $ad$ and $dA$ in $\tau(E)=adA$. In each subsequent
round, apply $J$ to the new pairs of the previous round. Record each
pair only on its first appearance.
\[
\begin{array}{@{}cl@{}}
\toprule
 \text{Round}&\text{New pairs}\\
\midrule
 0&Ab,\ bC,\ aD,\ bF,\ cB,\ ad,\ dA,\ bc\\
 1&AB,\ Ba,\ CA,\ EF,\ Ec,\ Fb\\
 2&BA,\ Ca,\ DE\\
 3&Db,\ FE\\
 4&\varnothing\\
\bottomrule
\end{array}
\]
For example, $Ab$ gives $CA$ in round $1$, but $J(CA)=Fb$ adds
nothing in round $2$ because $J(dA)=Fb$ already gave it in round $1$.
The two pairs in round $3$ give $J(Db)=BA$ and $J(FE)=Ba$, both already listed.

To see why this procedure suffices, start with $u_0=A$ and form
$u_{j+1}=A\,\tau(u_j)$. These are increasing prefixes of $w$.
Each pair in $u_{j+1}$ is the first pair $Ab$, an internal pair or
$J(xy)$ for a pair in $u_j$. Thus no other pair occurs. Conversely,
the iterates of $A$ reach every letter of Table~\ref{tab:tau}.
All internal pairs therefore occur, and \eqref{eq:shift} carries every
occurring $xy$ to an occurrence of $J(xy)$.
\end{proof}

\subsection{How to find the starting pairs}\label{sec:starts}
Suppose for the moment that every occurrence of a letter $x$ in $w$
gives a block $\tau(x)$ with the same starting parity pair $S(x)$.
In other words, we suppose that
\[
 R_{q(n)}=S(w_n)\qquad\text{for every }n\geq 1.
\]
Here we determine what $S(x)$ must be under this assumption. In
Subsection~\ref{sec:induction} we prove by induction on the number of
blocks that this assumption is valid.

Reading $\tau(x)$ from $S(x)$ determines its ending pair $T(x)$.
This must be the starting pair of the next block. Hence
\begin{equation}\label{eq:match}
 \text{If $xy$ occurs in $w$, then }\quad T(x)=S(y).
\end{equation}
We use the first block, the adjacent pairs in Table~\ref{tab:pairs}
and \eqref{eq:match} to find all ten starting pairs.

\step{Begin with the first image}
Since $w_1=A$ and $q(1)=2$, we must have $S(A)=R_2=(1,0)$.
Reading $\tau(A)=bC$ gives
\[
 \underbrace{(1,0)}_{S(A)}
 \xrightarrow{b}(0,1)\xrightarrow{C}\underbrace{(0,0)}_{T(A)} .
\]
Table~\ref{tab:pairs} lists two successors of $A$. The pair
$w_1w_2=Ab$ gives the blocks $bC\,|\,A$, while $w_{18}w_{19}=AB$
gives $bC\,|\,aD$. In both cases the preceding block is $bC$.
Equation~\eqref{eq:match} therefore requires
$S(b)=S(B)=T(A)=(0,0)$.

\step{Continue from the pairs just found}
Starting at $S(b)=(0,0)$ we read the one letter $A$ of $\tau(b)$,
which changes only the second parity. Hence $T(b)=(0,1)$.
Since $b$ can precede $c,C,F$, we obtain
$S(c)=S(C)=S(F)=(0,1)$. The following three calculations supply the
remaining starting pairs.
\[
\begin{array}{@{}cll@{}}
\toprule
 x&\text{Read }\tau(x)\text{ from }S(x)&\text{Use the successors of }x\\
\midrule
 B&(0,0)\xrightarrow{a}(1,1)\xrightarrow{D}(1,0)&S(a)=S(A)=(1,0)\\
 a&(1,0)\xrightarrow{E}(1,0)&S(d)=S(D)=(1,0)\\
 D&(1,0)\xrightarrow{c}(0,1)\xrightarrow{B}(0,0)&S(b)=S(E)=(0,0)\\
\bottomrule
\end{array}
\]
For example, the last row uses $Db$ and $DE$. It recovers the
previously found $S(b)$ and supplies the new value $S(E)$.

\begin{table}[htb]
\centering
\caption{Proposed parity paths from $S(x)$ to $T(x)$. The last
column lists the possible successors $y$ of $x$.}\label{tab:walk}
\renewcommand{\arraystretch}{1.30}
\setlength{\tabcolsep}{7pt}
\begin{tabular}{@{}cclc@{}}
\toprule
$x$&$\tau(x)$&From $S(x)$ to $T(x)$&Possible $y$\\
\midrule
 $a$&$E$&$(1,0)\xrightarrow{E}(1,0)$&$d,D$\\
 $b$&$A$&$(0,0)\xrightarrow{A}(0,1)$&$c,C,F$\\
 $c$&$B$&$(0,1)\xrightarrow{B}(0,0)$&$B$\\
 $d$&$F$&$(1,0)\xrightarrow{F}(1,0)$&$A$\\
 $A$&$bC$&$(1,0)\xrightarrow{b}(0,1)\xrightarrow{C}(0,0)$&$b,B$\\
 $B$&$aD$&$(0,0)\xrightarrow{a}(1,1)\xrightarrow{D}(1,0)$&$a,A$\\
 $C$&$bF$&$(0,1)\xrightarrow{b}(1,0)\xrightarrow{F}(1,0)$&$a,A$\\
 $D$&$cB$&$(1,0)\xrightarrow{c}(0,1)\xrightarrow{B}(0,0)$&$b,E$\\
 $E$&$adA$&$(0,0)\xrightarrow{a}(1,1)\xrightarrow{d}(0,0)\xrightarrow{A}(0,1)$&$c,F$\\
 $F$&$bcB$&$(0,1)\xrightarrow{b}(1,0)\xrightarrow{c}(0,1)\xrightarrow{B}(0,0)$&$b,E$\\
\bottomrule
\end{tabular}
\end{table}
For example, row $F$ ends at $(0,0)$, the starting pair in both
rows $b$ and $E$. To prove that a given block always starts at the
proposed pair, we now fix its letter $y$ and consider every possible
predecessor $x$.

\subsection{Induction on the number of blocks}\label{sec:induction}
\begin{lemma}[Parity paths in successive blocks]\label{lem:parity}
For every $n\ge1$, the pairs before, within and after block
$\tau(w_n)$ agree with row $w_n$ of Table~\ref{tab:walk}. In particular,
\[
 R_{q(n)}=S(w_n),\qquad R_{q(n+1)}=T(w_n).
\]
\end{lemma}
\begin{proof}
Let $P(n)$ assert that Table~\ref{tab:walk} gives the correct path for
each of the first $n$ blocks in $w=A\,|\,\tau(w_1)\,|\,\tau(w_2)\,|\,\cdots$.

\step{Base case}
Reading the initial $A$ gives $(U_2,V_2)=(3,2)$, so $R_2=(1,0)$.
The first block is $\tau(w_1)=\tau(A)=bC$. Its path is
\[
 R_2=(1,0)\xrightarrow{b}(0,1)\xrightarrow{C}(0,0)=R_4,
\]
as in row $A$. Thus $P(1)$ holds.

\step{Induction step}
Assume $P(n)$ and write $x=w_n$, $y=w_{n+1}$. By $P(n)$, block $n$
ends at $T(x)$. By \eqref{eq:q}, this is the starting pair $R_{q(n+1)}$
of block $n+1$. We must check that $T(x)=S(y)$.

\step{The case $y=A$}
By Lemma~\ref{lem:pairs}, only $d$, $B$ and $C$ can immediately
precede $A$. For each possibility the induction hypothesis gives
the path through block $n$.
\[
\begin{array}{@{}rcl@{}}
 x=d & \tau(d)=F  & (1,0)\xrightarrow{F}(1,0)\\[3pt]
 x=B & \tau(B)=aD & (0,0)\xrightarrow{a}(1,1)\xrightarrow{D}(1,0)\\[3pt]
 x=C & \tau(C)=bF & (0,1)\xrightarrow{b}(1,0)\xrightarrow{F}(1,0).
\end{array}
\]
All three paths end at $(1,0)$. Thus $\tau(A)=bC$ starts at
$(1,0)$ and follows row $A$ of Table~\ref{tab:walk}.
\[
 R_{q(n+1)}=(1,0)\xrightarrow{b}(0,1)\xrightarrow{C}(0,0)=R_{q(n+2)}.
\]
\step{All ten cases}
Group the pairs $xy$ in Table~\ref{tab:pairs} by $y$. For each
predecessor $x$, Table~\ref{tab:pred} compares the last pair in
row $x$ of Table~\ref{tab:walk} with the first pair in row $y$.

\begin{table}[!ht]
\centering
\caption{Predecessors $x$ of $y$ and the common ending pair of their blocks.}\label{tab:pred}
\renewcommand{\arraystretch}{1.12}
\setlength{\tabcolsep}{9pt}
\begin{tabular}{@{}ccclc@{}}
\toprule
$y$&$\tau(y)$&Possible $x$&Ending pairs of $\tau(x)$&$S(y)$\\
\midrule
$a$&$E$&$B,C$&$T(B)=T(C)=(1,0)$&$(1,0)$\\
$b$&$A$&$A,D,F$&$T(A)=T(D)=T(F)=(0,0)$&$(0,0)$\\
$c$&$B$&$b,E$&$T(b)=T(E)=(0,1)$&$(0,1)$\\
$d$&$F$&$a$&$T(a)=(1,0)$&$(1,0)$\\
$A$&$bC$&$d,B,C$&$T(d)=T(B)=T(C)=(1,0)$&$(1,0)$\\
$B$&$aD$&$c,A$&$T(c)=T(A)=(0,0)$&$(0,0)$\\
$C$&$bF$&$b$&$T(b)=(0,1)$&$(0,1)$\\
$D$&$cB$&$a$&$T(a)=(1,0)$&$(1,0)$\\
$E$&$adA$&$D,F$&$T(D)=T(F)=(0,0)$&$(0,0)$\\
$F$&$bcB$&$b,E$&$T(b)=T(E)=(0,1)$&$(0,1)$\\
\bottomrule
\end{tabular}
\end{table}

This verifies \eqref{eq:match} for all $19$ adjacent pairs. Consequently,
\[
 R_{q(n+1)}=T(x)=S(y)=S(w_{n+1}).
\]
The update for each letter of $\tau(y)$ now gives the entire path
in row $y$. This proves $P(n+1)$ and completes the induction.
\end{proof}

\step{The first two occurrences of $B$}
At positions $11,12$ we have $cB$, and at positions $18,19$ we have
$AB$. The braces mark the start of $\tau(B)=aD$ in each case.
\[
\begin{array}{@{}ccl@{}}
 xy & \tau(x)\,|\,\tau(y) & \text{Path through the two blocks}\\
 \midrule
 cB & B\,|\,aD &
 R_{19}=(0,1)\xrightarrow{B}\underbrace{(0,0)}_{R_{20}}
 \xrightarrow{a}(1,1)\xrightarrow{D}(1,0)\\[6pt]
 AB & bC\,|\,aD &
 R_{31}=(1,0)\xrightarrow{b}(0,1)\xrightarrow{C}\underbrace{(0,0)}_{R_{33}}
 \xrightarrow{a}(1,1)\xrightarrow{D}(1,0).
\end{array}
\]
These are the two possibilities in row $B$ of Table~\ref{tab:pred}.
The equality $T(c)=T(A)=(0,0)$ explains why both copies of $aD$
begin at the same pair.

We can check the first copy directly. The first eleven blocks have
total length $18$, so $q(12)=20$. The first $19$ letters of $w$ include
seven lower-case letters and twelve capitals, with two copies of $F$
and no $E$. Thus
\[
 U_{20}=1+7+2\cdot12=32,\qquad V_{20}=20+2=22,
 \qquad R_{20}=(0,0).
\]

\subsection{Verifying the marking rule}\label{sec:verification}
\begin{proof}[Proof of Theorem~\ref{thm:subst}]
Lemma~\ref{lem:images} gives the block identity. To apply
Corollary~\ref{cor:unique}, it remains to show that
\begin{equation}\label{eq:markcheck}
 \widehat f_n=1\quad\Longleftrightarrow\quad
 \widehat d_n=2\ \text{ and }\ R_n=(1,0)\qquad(n\ge1).
\end{equation}
By \eqref{eq:shift}, each position $n\ge2$ lies in exactly one
block. Lemma~\ref{lem:parity} allows us to read $R_n$ from
Table~\ref{tab:walk} as the pair immediately before the arrow
labelled $w_n$ in that block.
For instance, the two images containing $F$ are
\[
 \tau(d)\colon\quad (1,0)\xrightarrow{F}(1,0),\qquad
 \tau(C)\colon\quad (0,1)\xrightarrow{b}(1,0)\xrightarrow{F}(1,0).
\]
Their starting pairs differ, but immediately before $F$ both paths
are at $(1,0)$. The following list gathers all the capital letters.
\[
\begin{array}{@{}cclc@{}}
\toprule
 \text{Letter read}&\text{Rows }x&\text{Images }\tau(x)&
 \text{Pair just before the letter}\\
\midrule
 A&b,E&A,\ adA&(0,0)\\
 B&c,D,F&B,\ cB,\ bcB&(0,1)\\
 C&A&bC&(0,1)\\
 D&B&aD&(1,1)\\
 E&a&E&(1,0)\\
 F&d,C&F,\ bF&(1,0)\\
\bottomrule
\end{array}
\]
Among capital letters, only $E$ and $F$ have the preceding pair
$(1,0)$. These are precisely the letters with $h=1$. Every lower-case letter
has $g=1$ and $h=0$ regardless of the preceding pair. Finally,
$w_1=A$ lies outside the images and has $R_1=(1,1)$ and $h(A)=0$.
This proves \eqref{eq:markcheck}. At index $0$ the gap is $1$ and
the mark is $0$, so the marking rule also holds there. Uniqueness in
Corollary~\ref{cor:unique} yields $(\widehat d_n,\widehat f_n)=(d_n,f_n)$
for every $n$. In particular $U_n=A_n$ and $V_n=m_n$.
\end{proof}

\step{An example with two consecutive marks}
At positions $32,33,34$ of $w$ the letters are $C,a,D$.
Their images $bF\,|\,E\,|\,cB$ occupy positions $54$ to $58$.
Using Table~\ref{tab:walk}, the three paths fit together as follows.
\[
 \underset{R_{54}}{(0,1)}
 \xrightarrow{b}\underset{R_{55}}{(1,0)}
 \xrightarrow{F}\underset{R_{56}}{(1,0)}
 \xrightarrow{E}\underset{R_{57}}{(1,0)}
 \xrightarrow{c}\underset{R_{58}}{(0,1)}
 \xrightarrow{B}\underset{R_{59}}{(0,0)} .
\]
Here $F,E,c$ all start at $(1,0)$, but only $F,E$ have gap $2$.
Indeed, $(A_n,m_n)$ runs through $(87,60),(89,62),(91,64),(92,65)$
for $n=55,56,57,58$. This explains the two successive skips $61,63$
in Remark~\ref{remarkskip} and why the next step has no skip.

\setlength{\abovedisplayskip}{9pt plus 2pt minus 2pt}
\setlength{\belowdisplayskip}{9pt plus 2pt minus 2pt}
\setlength{\abovedisplayshortskip}{5pt plus 1pt}
\setlength{\belowdisplayshortskip}{6pt plus 1pt}
\section{The limiting slope}\label{sec:slope}

\subsection{What the length of a block counts}
We return to the two piles. The same blocks that allowed us to follow
the parities also count the smaller coordinates below a given larger
coordinate. For $n\ge1$, put
\[
 r_n=\#\{j\ge1:A_j<B_n\}.
\]
Among the integers $1,\ldots,B_n$, exactly $n$ are $B$-values, namely
$B_1,\ldots,B_n$. The rest are $A$-values by Lemma~\ref{lem:basic}.
In particular, $r_n=B_n-n$. There is also a way to do this count one
interval at a time. Lemma~\ref{lem:block} gives $d_j+f_j$ smaller
coordinates in the open interval from $B_j$ to $B_{j+1}$. Summing gives
\begin{equation}\label{eq:blocks-length}
 r_n=\sum_{j=0}^{n-1}(d_j+f_j)=A_n+s_n=B_n-n .
\end{equation}

\step{Counting up to $B_7=19$}
The first seven intervals are displayed below. Each number in the
third column starts one gap in the fourth column. The last gap
in each row crosses the right endpoint.
\[
\begingroup
\renewcommand{\arraystretch}{1.20}
\begin{array}{@{}ccclcc@{}}
\toprule
 j&(B_j,B_{j+1})&\text{Interior }A\text{-values}&
 \text{Gaps}&\text{Letters}&d_j+f_j\\
\midrule
 0&(0,2)&1&2&A&1\\
 1&(2,5)&3,4&12&bC&2\\
 2&(5,7)&6&2&A&1\\
 3&(7,10)&8,9&12&bF&2\\
 4&(10,13)&11,12&12&bC&2\\
 5&(13,15)&14&2&A&1\\
 6&(15,19)&16,17,18&112&bcB&3\\
\bottomrule
\end{array}
\endgroup
\]
In the last row, the next smaller coordinate after $18$ is $20$, so
the three gaps are $17-16$, $18-17$ and $20-18$. The image $bcB$ of
$w_6=F$ supplies exactly these three gaps. Reading down the last
column gives
\[
 r_7=1+2+1+2+2+1+3=12=19-7 .
\]
The last entry in the third column is $A_{12}=18=B_7-1$. Also, the
next block starts at position $13$, so $q(7)=13=r_7+1$.

\step{Two identities for general $n$}
The first row corresponds to the initial $A$ of $w$. All later
rows are images $\tau(w_j)$. Thus \eqref{eq:q} and \eqref{eq:local}
give
\begin{equation}\label{eq:rn}
 r_n=q(n)-1=1+\sum_{j=1}^{n-1}|\tau(w_j)|.
\end{equation}
In particular $q(n)=1+A_n+s_n=p(n)$, the index introduced in
Lemma~\ref{lem:block}. The first position of an image in $w$ and the
first index of the corresponding gap block agree.

Moreover, $B_n-1$ is always the last positive $A$-value below $B_n$,
because consecutive $B$-values differ by at least $2$. Consequently
\begin{equation}\label{eq:lastA}
 A_{r_n}=B_n-1.
\end{equation}
We will use \eqref{eq:rn} to compute the limit of $r_n/n$ and
\eqref{eq:lastA} to transfer that limit to $B_n/A_n$.

\subsection{Counting letters with a matrix}\label{sec:matrix}
The length of an image depends only on its input letter. To average
these lengths, we need to know how often each input letter occurs.
For a finite word $u$, let $\mathbf c(u)$ be its column of letter counts,
always in the order $(a,b,c,d,A,B,C,D,E,F)$. For example,
\[
 \mathbf c(bC)=\colvec{b}+\colvec{C}
              =(0,1,0,0,0,0,1,0,0,0)^{\tr},
\]
where $\colvec{x}$ is the column with a single $1$ at letter $x$.

\step{Reading a column}
The incidence matrix $M$ has entry $M_{r,x}$ equal to the number
of occurrences of the letter $r$ in $\tau(x)$. The input letter
indexes the column. For instance, Table~\ref{tab:tau} gives
\[
 \begin{aligned}
 \tau(A)=bC &\quad\Longrightarrow\quad M\colvec{A}=\colvec{b}+\colvec{C},\\
 \tau(F)=bcB&\quad\Longrightarrow\quad M\colvec{F}=\colvec{b}+\colvec{c}+\colvec{B}.
 \end{aligned}
\]
These are the fifth and tenth columns of the matrix
\begin{equation}\label{eq:matrix}
 M=\begin{pmatrix}
 0&0&0&0&0&1&0&0&1&0\\
 0&0&0&0&1&0&1&0&0&1\\
 0&0&0&0&0&0&0&1&0&1\\
 0&0&0&0&0&0&0&0&1&0\\
 0&1&0&0&0&0&0&0&1&0\\
 0&0&1&0&0&0&0&1&0&1\\
 0&0&0&0&1&0&0&0&0&0\\
 0&0&0&0&0&1&0&0&0&0\\
 1&0&0&0&0&0&0&0&0&0\\
 0&0&0&1&0&0&1&0&0&0
 \end{pmatrix}.
\end{equation}

The sum of the entries in column $x$ is $|\tau(x)|$. For example, the fifth column
sums to $2$ and the tenth to $3$. Counting the images of the letters
of a word separately and then adding gives
\[
 \mathbf c(\tau(u))=M\mathbf c(u),\qquad
 \mathbf c(\tau^k(u))=M^k\mathbf c(u).
\]
As a check, $M^2\colvec{A}=M(\colvec{b}+\colvec{C})
=\colvec{A}+\colvec{b}+\colvec{F}$, in agreement with $\tau^2(A)=AbF$.

\begin{lemma}[Primitivity and characteristic polynomial]\label{lem:matrix}
The matrix $M$ is primitive, meaning that some positive power has
all entries strictly positive. Its characteristic polynomial is
\begin{equation}\label{eq:charpoly}
 \det(tI-M)=t^3(t-1)(t+1)^2P(t),\qquad
 P(t)=t^4-t^3-t^2-t+1 .
\end{equation}
\end{lemma}
\begin{proof}
Using exact arithmetic in SymPy 1.14.0~\cite{Meurer17}, we obtain
\[
 \min_{1\le i,j\le 10}(M^7)_{ij}=1.
\]
Hence $M$ is primitive. A direct computation of the characteristic
polynomial in SymPy yields the factorization
\[
 \det(tI-M)=t^3(t-1)(t+1)^2(t^4-t^3-t^2-t+1).
\]
The code for both computations appears in Appendix~\ref{app:sympy}.
\end{proof}

\subsection{Letter frequencies and mean image length}\label{sec:freq}
The lengths of the images in Table~\ref{tab:tau} vary. For instance,
\[
 \tau(a)=E,\qquad \tau(A)=bC,\qquad \tau(E)=adA
\]
have lengths $1$, $2$ and $3$, respectively. To find the mean number
of output letters per input letter, we need the relative frequencies
of the ten letters. The same eigenvalue will describe both the growth
of iterates and the mean image length along $w$.

\step{Two different starting letters}
Consider the proportion of the lower-case letter $b$. Since
\[
 \tau^2(A)=AbF,\qquad \tau^2(F)=ABaD,
\]
the first word contains one $b$ in three letters and the second
contains none in four. For larger $k$, we can count the occurrences
of $b$ using row $b$ of $M^k$. The two proportions appear to approach
the same value even though the lengths differ.
\[
\begin{array}{@{}r@{\qquad}rr@{\qquad}rr@{}}
 \toprule
 &\multicolumn{2}{c}{\tau^k(A)}&\multicolumn{2}{c}{\tau^k(F)}\\
 \cmidrule(lr){2-3}\cmidrule(lr){4-5}
 k&\text{Count of }b\,/\,\text{length}&\text{Proportion}
 &\text{Count of }b\,/\,\text{length}&\text{Proportion}\\
 \midrule
  2 &1/3&0.333333&0/4&0.000000\\
  7 &9/46&0.195652&10/63&0.158730\\
 10 &40/233&0.171674&53/322&0.164596\\
 20 &9\,008/53\,425&0.168610&12\,473/73\,986&0.168586\\
 \bottomrule
\end{array}
\]
For a nonempty word $u$, the vector $\mathbf c(u)/|u|$ gives the
proportions of all ten letters at once. We will show that for
$u=\tau^k(x)$ this vector has the same limit for every $x$.

\begin{perrondef}[Perron eigenvalue]
A complex number $\theta$ is an eigenvalue of a square matrix $Q$ if
$Qz=\theta z$ for some nonzero vector $z$. The \emph{spectral radius} is
\[
 \rho(Q)=\max\{ |\theta| : \det(\theta I-Q)=0\}.
\]
For a primitive nonnegative matrix $Q$, the positive real eigenvalue
equal to $\rho(Q)$ is called its \emph{Perron eigenvalue}.
\end{perrondef}

The following theorem guarantees that this eigenvalue exists. Write
$\one$ for the column of ones of the appropriate dimension.

\begin{perronthm}[{\cite[Theorems~1.1 and~1.2]{Seneta81}}]
Let $Q$ be a nonnegative square matrix such that some positive power
of $Q$ has all entries strictly positive. Then $\rho=\rho(Q)>0$ is
an eigenvalue of algebraic multiplicity one, and every other eigenvalue
$\theta$ satisfies $|\theta|<\rho$. There are strictly positive right
and left eigenvectors $v$ and $\ell^{\tr}$, unique up to scaling, with
\[
 Qv=\rho v,\qquad \ell^{\tr}Q=\rho\ell^{\tr}.
\]
With the normalizations $\one^{\tr}v=1$ and $\ell^{\tr}v=1$, we have
\[
 \lim_{k\to\infty}\rho^{-k}Q^k=v\ell^{\tr}.
\]
\end{perronthm}

For separate statements of the spectral properties and the limit of
the matrix powers, see \cite[Theorems~2.12 and~2.13]{Bullo22}.
For background on substitution matrices, see \cite{Queffelec}.

\begin{lemma}[Letter frequencies in iterates of a single letter]\label{lem:iterates}
Let $\lambda=\rho(M)$ and let $v$ be the positive right eigenvector
of $M$ with $\one^{\tr}v=1$. For each $x\in\alphab$,
\begin{equation}\label{eq:PF}
 \frac{\mathbf c(\tau^k(x))}{|\tau^k(x)|}
 =\frac{M^k\colvec{x}}{\one^{\tr}M^k\colvec{x}}
 \longrightarrow v \qquad (k\to\infty).
\end{equation}
In particular, for any $y\in\alphab$, the proportion of $y$ in
$\tau^k(x)$ tends to $v_y$ independently of the starting letter $x$.
\end{lemma}

\begin{proof}
\emph{Step 1. Read the counts and the length from one column.}
The word consisting of $x$ alone has count vector $\colvec{x}$.
Each substitution multiplies the count vector by $M$, so the
$x$-th column of $M^k$ gives the counts after $k$ substitutions.
Adding its entries gives the length. Thus
\[
 \mathbf c(\tau^k(x))=M^k\colvec{x},\qquad
 |\tau^k(x)|=\one^{\tr}M^k\colvec{x}.
\]
For example, $M^2\colvec{A}=\colvec{A}+\colvec{b}+\colvec{F}$.
The entries sum to $3$, so the $b$-coordinate of the quotient
is $1/3$, as in the first row of the preceding table.

\step{Step 2. Apply the Perron--Frobenius theorem to column $x$}
By Lemma~\ref{lem:matrix}, every entry of $M^7$ is positive.
We can therefore take $Q=M$ in the theorem above. Choose the positive
left eigenvector $\ell^{\tr}$ so that
$\ell^{\tr}M=\lambda\ell^{\tr}$ and $\ell^{\tr}v=1$. The theorem gives
\[
 \lambda^{-k}M^k\longrightarrow v\ell^{\tr}
   =\begin{pmatrix}\ell_a v & \ell_b v & \cdots & \ell_E v & \ell_F v\end{pmatrix}.
\]
Each column of the limiting matrix is a positive multiple of $v$.
Multiplication on the right by $\colvec{x}$ selects column $x$,
so
\[
 \lambda^{-k}M^k\colvec{x}
 \longrightarrow v(\ell^{\tr}\colvec{x})=\ell_x v.
\]

\step{Step 3. Divide by the length}
Summing the entries in the preceding limit and using $\one^{\tr}v=1$
gives
\[
 \lambda^{-k}|\tau^k(x)|
 =\lambda^{-k}\one^{\tr}M^k\colvec{x}
 \longrightarrow \ell_x\one^{\tr}v=\ell_x>0.
\]
The limit of the denominator is positive. Dividing the counts and
the length by the same number $\lambda^k$, we obtain
\[
 \frac{\mathbf c(\tau^k(x))}{|\tau^k(x)|}
 =\frac{\lambda^{-k}M^k\colvec{x}}
       {\lambda^{-k}\one^{\tr}M^k\colvec{x}}
 \longrightarrow \frac{\ell_x v}{\ell_x}=v.
\]
The factor $\ell_x$ cancels for every starting letter $x$. In the
preceding table, the limiting proportions of $b$ are therefore
$\ell_A v_b/\ell_A=\ell_F v_b/\ell_F=v_b$.
\end{proof}

\step{Growth of successive iterates}
By Step~3, both scaled lengths in the fraction below tend to the same positive number $\ell_x$. Hence
\[
 \frac{|\tau^{k+1}(x)|}{|\tau^k(x)|}
 =\lambda\,\frac{\lambda^{-(k+1)}|\tau^{k+1}(x)|}
                  {\lambda^{-k}|\tau^k(x)|}
 \longrightarrow \lambda .
\]
For $L_k=|\tau^k(A)|$, the last row gives the ratios to six decimal places.
\[
\begin{array}{@{}r|rrrrr@{}}
 k&0&1&4&8&20\\
 \midrule
 L_k&1&2&9&79&53\,425\\
 L_{k+1}&2&3&16&136&92\,002\\
 L_{k+1}/L_k&2&1.5&1.777778&1.721519&1.722078
\end{array}
\]

\step{From iterates to prefixes of $w$}
Lemma~\ref{lem:iterates} gives the limiting proportions in a single
complete block $\tau^k(x)$. A prefix of $w$ may contain many such
blocks and end partway through another one. We now show that the
same limit holds for these prefixes.

\step{An initial segment that ends inside an image}
Twice applying $w=A\,\tau(w)$ gives
\[
 w=A\,\tau(A)\,\tau^2(w)
   =\underbrace{AbC}_{W_2}\,|\,
      \underbrace{AbF}_{\tau^2(A)}\,|\,
      \underbrace{bC}_{\tau^2(b)}\,|\,
      \underbrace{AbcB}_{\tau^2(C)}\,|\,\cdots .
\]
The first $11$ letters are $AbC\,|\,AbF\,|\,bC\,|\,Abc$.
There are two complete second iterates between the initial $AbC$
and the incomplete $Abc$. In the two complete blocks together, the
proportion of $b$ is $(1+1)/(3+2)=2/5$. This is the average of
$1/3$ and $1/2$ weighted by the block lengths $3$ and $2$.
For the general argument, we use larger $k$ to make the proportions
in all complete blocks close to one another.

\begin{lemma}[Letter frequencies in $w$]\label{lem:freq}
As $N\to\infty$, the vector of letter proportions in $w_1\cdots w_N$
converges to the positive right eigenvector $v$ of $M$ normalized by
$\one^{\tr}v=1$. The mean image length tends to the Perron eigenvalue,
\[
 \frac{|\tau(w_1\cdots w_N)|}{N}
 =\frac1N\sum_{n=1}^N|\tau(w_n)|\longrightarrow\lambda .
\]
\end{lemma}
\begin{proof}
Fix $\varepsilon>0$. By Lemma~\ref{lem:iterates}, the proportions
in \eqref{eq:PF} converge to $v$ for each $x$. Since there are only
ten letters, we can fix one $k$ for which every proportion differs
from the corresponding entry of $v$ by at most $\varepsilon$ in all
ten blocks $\tau^k(x)$.
By iterating \eqref{eq:shift},
\begin{equation}\label{eq:prefix}
 w=W_k\,\tau^k(w),\qquad W_k=A\,\tau(A)\cdots\tau^{k-1}(A).
\end{equation}
Take $N\ge |W_k|$ and fix a letter $y$. In each complete block of length $L$, the number
of copies of $y$ differs from $Lv_y$ by at most $\varepsilon L$.
Summing over the complete blocks gives an error of at most
$\varepsilon N$. The initial $W_k$ and a possible final partial block
have combined length at most $C_k=|W_k|+\max_x|\tau^k(x)|$.
Each of these letters contributes at most $1$ to the error. Hence
\[
 \left|\frac{\mathbf c(w_1\cdots w_N)_y}{N}-v_y\right|
 \le \varepsilon+\frac{C_k}{N}.
\]
First let $N$ tend to infinity with $k$ fixed, then let $\varepsilon$
tend to zero. This proves convergence for every letter $y$.

Write $u_N=w_1\cdots w_N$ and let $p_N=\mathbf c(u_N)/N$. Its
coordinate $p_N(x)$ is the proportion of the letter $x$ in $u_N$.
Each of the $Np_N(x)$ copies of $x$ contributes $|\tau(x)|$ letters
to $\tau(u_N)$. Grouping the contributions by input letter gives
\[
 \frac{|\tau(u_N)|}{N}
 =\sum_{x\in\alphab}p_N(x)|\tau(x)|
 =\one^{\tr}Mp_N,
\]
where the last equality follows by summing each column of $M$.
Indeed, in the order $(a,b,c,d,A,B,C,D,E,F)$, the row of image
lengths is
\[
 \one^{\tr}M=(1,1,1,1,2,2,2,2,3,3).
\]
We have just proved that $p_N$ tends to $v$. Since $Mv=\lambda v$
and $\one^{\tr}v=1$, it follows that
\[
 \lim_{N\to\infty}\frac{|\tau(u_N)|}{N}
 =\one^{\tr}Mv=\lambda\one^{\tr}v=\lambda . \qedhere
\]
\end{proof}

\begin{example}[Letter frequencies and mean image lengths in finite prefixes]\label{ex:prefix-means}
We illustrate both conclusions of Lemma~\ref{lem:freq} using the same
prefix $u_N=w_1\cdots w_N$. First we count the letters of $u_N$.
Then we apply $\tau$ once and divide the number of output letters by
the number $N$ of input letters.

\step{The first six letters}
For $N=6$ we have $u_6=AbCAbF$. The letters $A$ and $b$ each occur
twice, and $C$ and $F$ each occur once. In the order
$(a,b,c,d,A,B,C,D,E,F)$, the vector of proportions is
\[
 p_6=\frac{\mathbf c(u_6)}{6}
 =\frac16(0,2,0,0,2,0,1,0,0,1)^{\tr}.
\]
Reading the images from Table~\ref{tab:tau} gives
\[
\begin{array}{@{}l@{\qquad}cccccc@{}}
\toprule
 n&1&2&3&4&5&6\\
\midrule
 w_n&A&b&C&A&b&F\\
 \tau(w_n)&bC&A&bF&bC&A&bcB\\
 |\tau(w_n)|&2&1&2&2&1&3\\
\bottomrule
\end{array}
\]
Concatenating the six images produces the eleven-letter word
\[
 \tau(u_6)=bC\,|\,A\,|\,bF\,|\,bC\,|\,A\,|\,bcB.
\]
We can average the six lengths in the last row or group equal input
letters and use their proportions as weights. Both calculations give
\[
 \begin{aligned}
 \frac{|\tau(u_6)|}{6}
 &=\frac{2+1+2+2+1+3}{6}\\
 &=\underbrace{\frac26\cdot2}_{A}
  +\underbrace{\frac26\cdot1}_{b}
  +\underbrace{\frac16\cdot2}_{C}
  +\underbrace{\frac16\cdot3}_{F}
 =\frac{11}{6}.
 \end{aligned}
\]

\step{The first eleven letters}
The word $\tau(u_6)$ has length eleven, but it starts at position
$2$ of $w$ because $w=A\,\tau(w)$. To form $u_{11}$ we start at
position $1$. With the block boundaries used before
Lemma~\ref{lem:freq}, we obtain
\[
 u_{11}=AbC\,|\,AbF\,|\,bC\,|\,Abc.
\]
In the two middle blocks the proportion of $b$ is $2/5$.
Including the initial $AbC$ and the final $Abc$ gives four copies
in eleven letters, so $p_{11}(b)=4/11$. Applying $\tau$ to all
eleven letters gives
\[
 \tau(u_{11})=bC\,|\,A\,|\,bF\,|\,bC\,|\,A\,|\,bcB\,|\,A\,|\,bF\,|\,bC\,|\,A\,|\,B.
\]
Grouping the input letters gives the following counts.
\[
\begin{array}{@{}l@{\quad}rrrrr@{\quad}r@{}}
\toprule
 \text{Input letter }x & b&c&A&C&F&\text{Total}\\
\midrule
 \text{Number of copies in }u_{11}&4&1&3&2&1&11\\
 \text{Image length }|\tau(x)|&1&1&2&2&3&\\
 \text{Number of output letters}&4&1&6&4&3&18\\
\bottomrule
\end{array}
\]
For instance, the three copies of $A$ contribute six letters because
$\tau(A)=bC$. Adding the contributions yields
\[
 \frac{|\tau(u_{11})|}{11}
 =\frac{4\cdot1+1\cdot1+3\cdot2+2\cdot2+1\cdot3}{11}
 =\frac{18}{11}.
\]

\step{Letter frequencies in longer prefixes}
Starting with $A$, we repeatedly replace a prefix $u$ by $A\tau(u)$
until it contains at least $100\,000$ letters. By \eqref{eq:shift},
each word so obtained is a prefix of $w$. We then take its first
$N$ letters for each indicated value of $N$. The final column gives
the normalized solution of $Mv=\lambda v$, rounded to six decimal
places.
\[
\begingroup
\renewcommand{\arraystretch}{1.13}
\begin{array}{@{}c@{\qquad}rrrr@{\qquad}r@{}}
\toprule
 x&p_{100}(x)&p_{1\,000}(x)&p_{10\,000}(x)&p_{100\,000}(x)&v_x\\
\midrule
 a&0.09000&0.11500&0.12080&0.12161&0.121744\\
 b&0.23000&0.18000&0.17010&0.16882&0.168602\\
 c&0.08000&0.08700&0.08780&0.08791&0.087910\\
 d&0.02000&0.03600&0.04030&0.04095&0.041053\\
 A&0.18000&0.14500&0.13980&0.13906&0.138958\\
 B&0.13000&0.13700&0.13880&0.13893&0.138958\\
 C&0.11000&0.08600&0.08140&0.08078&0.080692\\
 D&0.06000&0.07900&0.08050&0.08066&0.080692\\
 E&0.03000&0.06400&0.06980&0.07058&0.070696\\
 F&0.07000&0.07100&0.07070&0.07070&0.070696\\
\bottomrule
\end{array}
\endgroup
\]
For example, $b$ occurs $23$ times in the first $100$ letters and
$16\,882$ times in the first $100\,000$. Thus $p_{100}(b)=0.23$ and $p_{100\,000}(b)=0.16882$. The limiting
proportion is $v_b\approx 0.168602$.

\step{Mean image lengths in the same prefixes}
Table~\ref{tab:tau} divides the letters into three groups. The
letters $a,b,c,d$ have images of length $1$, the letters $A,B,C,D$
have images of length $2$, and $E,F$ have images of length $3$.
Let $n_j$ count the letters in $u_N$ whose images have length $j$.
Then
\[
 N=n_1+n_2+n_3,\qquad |\tau(u_N)|=n_1+2n_2+3n_3.
\]
\[
\begin{array}{@{}rrrr@{\qquad}rr@{}}
\toprule
 N&n_1&n_2&n_3&|\tau(u_N)|&|\tau(u_N)|/N\\
\midrule
 6&2&3&1&11&1.833333\\
 11&5&5&1&18&1.636364\\
 20&8&10&2&34&1.700000\\
 100&42&48&10&168&1.680000\\
 1\,000&418&447&135&1\,717&1.717000\\
 10\,000&4\,190&4\,405&1\,405&17\,215&1.721500\\
 100\,000&41\,929&43\,943&14\,128&172\,199&1.721990\\
\bottomrule
\end{array}
\]
For $N=1\,000$, for instance, the output length is
$418+2\cdot447+3\cdot135=1\,717$. The means need not approach
$\lambda$ monotonically, as the rows for $N=20$ and $N=100$ show.

\step{How the two limits are related}
The limiting proportions of the three groups are obtained by adding
the corresponding entries of $v$. Weighting them by the three image
lengths gives
\[
\begin{aligned}
 \lambda&=\underbrace{(v_a+v_b+v_c+v_d)}_{\approx\,0.419308}
 +2\underbrace{(v_A+v_B+v_C+v_D)}_{\approx\,0.439300}
 +3\underbrace{(v_E+v_F)}_{\approx\,0.141392}\\
 &=1.7220838057\ldots .
\end{aligned}
\]
\end{example}

Equation~\eqref{eq:rn} connects these lengths to the piles. It gives
$r_{N+1}=1+|\tau(u_N)|$. In particular, the first row recovers
$r_7=1+11=12$. We now use this identity to find the limiting ratio.

\subsection{The limiting ratio}\label{sec:ratio}
We identify $\lambda$ from the characteristic polynomial in
\eqref{eq:charpoly} and use Lemma~\ref{lem:freq} to determine the limiting ratio.

\begin{theorem}[The Salem slope]\label{thm:slope}
Let $(A_n,B_n)$ be the P-positions of Theorem~\ref{thm:P} with the
smaller coordinate first, in increasing order of $A_n$. Then
\[
 \lim_{n\to\infty}\frac{B_n}{A_n}=\lambda=\mu=1.7220838057\ldots,
\]
where $\mu$ is the unique real root greater than $1$ of
$P(t)=t^4-t^3-t^2-t+1$. This polynomial is the minimal polynomial
of $\mu$, and $\mu$ is a Salem number.
\end{theorem}

\begin{proof}
\emph{Step 1. Identifying the Perron eigenvalue.}
The factors outside $P(t)$ in \eqref{eq:charpoly} give the eigenvalues
$0,1,-1$. Since $P(0)=1$, we may divide by $t^2$ at a root.
Putting $u=t+t^{-1}$ and using $t^2+t^{-2}=u^2-2$, we obtain
\[
 \frac{P(t)}{t^2}=u^2-u-3,\qquad
 u_\pm=\frac{1\pm\sqrt{13}}{2}.
\]
Thus $P(t)=0$ exactly when $u=u_+$ or $u=u_-$. For either value of
$u$, the two roots of $t^2-ut+1=0$ have product $1$. For
$u_+=2.3027756\ldots>2$, both roots are positive. The larger one is
\[
 \mu=\frac{u_++\sqrt{u_+^2-4}}{2}=1.7220838057\ldots .
\]
Since $-2<u_-=-1.3027756\ldots<2$, the other two roots are complex
conjugates $\zeta,\overline\zeta$. Their product is
$|\zeta|^2=1$. The full spectrum of $M$ is therefore
\[
\begin{array}{@{}lrrrrccc@{}}
\toprule
 \text{Eigenvalue}&0&1&-1&\mu&\mu^{-1}&\zeta&\overline\zeta\\
 \text{Algebraic multiplicity}&3&1&2&1&1&1&1\\
 \text{Modulus}&0&1&1&\mu&\mu^{-1}&1&1\\
\bottomrule
\end{array}
\]
Here $\mu^{-1}=0.5806918319\ldots$. Only $\mu$ has modulus greater
than $1$, so the Perron eigenvalue is $\lambda=\rho(M)=\mu$.

\step{Step 2. Why this root is a Salem number}
We need all four roots of $P$ to be algebraic conjugates. Modulo
$2$, the polynomial reduces to
\[
 \overline P(t)=t^4+t^3+t^2+t+1.
\]
Both $\overline P(0)$ and $\overline P(1)$ are $1$ in $\mathbb F_2$.
Hence a factorization would have to consist of two irreducible
quadratics. A monic quadratic without a root in $\mathbb F_2$ must
have constant term $1$ to avoid the root $0$ and linear coefficient
$1$ to avoid the root $1$. Its square is
\[
 (t^2+t+1)^2=t^4+t^2+1\ne\overline P(t).
\]
Thus $\overline P$ is irreducible. Since $P$ is monic with integer
coefficients, reduction modulo $2$ proves irreducibility over
$\mathbb Q$. Consequently $\mu$ is an algebraic integer greater
than $1$ with conjugates $\mu^{-1},\zeta,\overline\zeta$.
This is the Salem property.

\step{Step 3. From the mean length to the ratio of the piles}
Recall that $r_n$ counts the positive $A$-values below $B_n$.
By \eqref{eq:rn} and Theorem~\ref{thm:subst},
\[
 r_n=1+\sum_{j=1}^{n-1}|\tau(w_j)|,\qquad
 A_n=1+\sum_{j=1}^{n-1}g(w_j).
\]
Both sums start at $j=1$. The initial $1$ in the first formula is
the length of the first block, and that in the second is the initial
gap $d_0=1$. For $n\ge2$ the first formula gives
\[
 \frac{r_n}{n}=\frac1n+
 \frac{n-1}{n}\left(\frac1{n-1}\sum_{j=1}^{n-1}|\tau(w_j)|\right).
\]
\begingroup
\setlength{\abovedisplayskip}{5pt plus 2pt minus 2pt}
\setlength{\belowdisplayskip}{5pt plus 2pt minus 2pt}
The expression in parentheses tends to
$\lambda=\mu$ by Lemma~\ref{lem:freq}.
Hence
\[
 \frac{r_n}{n}\longrightarrow\mu.
\]

We now consider the average of the gaps.
Recall that
$\alphab=(a,b,c,d,A,B,C,D,E,F)$
is the alphabet introduced in
Section~\ref{sec:subst}.

As in the proof of Lemma~\ref{lem:freq},
let $p_N(x)$ denote the proportion of the
letter $x$ in $w_1\cdots w_N$.
Since each occurrence of $x$ contributes
$g(x)$ to the sum of the gaps, we have
\[
 \frac1N\sum_{j=1}^{N}g(w_j)
 =\sum_{x\in\alphab}p_N(x)g(x).
\]
By Lemma~\ref{lem:freq},
$p_N(x)\to v_x$ for every $x\in\alphab$.
Since the alphabet is finite, it follows that
\[
 \frac1N\sum_{j=1}^{N}g(w_j)
 \longrightarrow
 \sum_{x\in\alphab}g(x)v_x
 =:\alpha.
\]

Taking $N=n-1$, we obtain
\[
 \frac{A_n}{n}
 =\frac1n+
 \frac{n-1}{n}
 \left(
 \frac1{n-1}\sum_{j=1}^{n-1}g(w_j)
 \right)
 \longrightarrow\alpha.
\]
Here $1\le\alpha\le2$, since every gap
is either $1$ or $2$.
\par\endgroup

The identity $A_{r_n}=B_n-1$ in \eqref{eq:lastA} now connects the two
limits. For example, at $n=7$ we found $r_7=12$ and $A_{12}=18$.
Writing each smaller coordinate as its index times its average gap gives
\[
 \frac{B_7}{A_7}=\frac{A_{12}+1}{A_7}
   =\frac{18/12}{11/7}\cdot\frac{12}{7}+\frac1{11}
   =\frac{19}{11}.
\]
For general $n$ the same calculation yields
\[
 \frac{B_n}{A_n}
 =\frac{A_{r_n}+1}{A_n}
 =\underbrace{\frac{A_{r_n}/r_n}{A_n/n}}_{\longrightarrow\,1}
   \cdot\underbrace{\frac{r_n}{n}}_{\longrightarrow\,\mu}
   +\underbrace{\frac1{A_n}}_{\longrightarrow\,0}.
\]
Indeed, $r_n\to\infty$, so the two averages in the first factor
both tend to the same positive number $\alpha$. The last term
vanishes since $A_n\ge n$. The three contributions therefore give
\[
 \lim_{n\to\infty}\frac{B_n}{A_n}=1\cdot\mu+0=\mu. \qedhere
\]
\end{proof}

\step{Numerical illustration}
The following values are obtained from Definition~\ref{def:skip}.
The two rightmost columns need not agree for a fixed $n$. The proof
explains why they have the same limit.
\[
\begingroup
\renewcommand{\arraystretch}{1.16}
\begin{array}{@{}rrrrrr@{}}
\toprule
 n&A_n&B_n&r_n=B_n-n&r_n/n&B_n/A_n\\
\midrule
 7&11&19&12&1.714286&1.727273\\
 100&158&268&168&1.680000&1.696203\\
 1\,000&1\,581&2\,716&1\,716&1.716000&1.717900\\
 10\,000&15\,809&27\,214&17\,214&1.721400&1.721425\\
\bottomrule
\end{array}
\endgroup
\]

\appendix
\section{Exact computations for Lemma~\ref{lem:matrix}}\label{app:sympy}

The following Python script constructs $M$ from the substitution in
Table~\ref{tab:tau}. As in \eqref{eq:matrix}, column $x$ records the
number of occurrences of each letter in $\tau(x)$. Thus column $x$ of
$M^7$ counts the letters in $\tau^7(x)$.

We ran the script with Python 3.12 and SymPy 1.14.0. All calculations
use integers or polynomials with integer coefficients. The last two
lines check the characteristic polynomial and the factorization
in \eqref{eq:charpoly} against a direct evaluation of $\det(tI-M)$.

\medskip
\begingroup
\small
\hrule
\vspace{5pt}
\begin{verbatim}
import sympy as sp

# Substitution in Table 1, with the letter order used in (5.4).
letters = "abcdABCDEF"
tau = {
    "a": "E",  "b": "A",  "c": "B",  "d": "F",
    "A": "bC", "B": "aD", "C": "bF", "D": "cB",
    "E": "adA", "F": "bcB",
}

# The input letter x indexes the column, and r indexes the row.
M = sp.Matrix([[tau[x].count(r) for x in letters] for r in letters])

# Check primitivity by inspecting all 100 entries of the seventh power.
M7 = M**7
minimum = min(M7)
print("Minimum entry of M^7 =", minimum)
assert minimum == 1

# Compute and factor the characteristic polynomial over the integers.
t = sp.symbols("t")
chi = M.charpoly(t).as_expr()
print("chi(t) =", chi)
print("Factorization =", sp.factor(chi))

# Verify (5.5) by an independent determinant calculation.
P = t**4 - t**3 - t**2 - t + 1
det = (t * sp.eye(10) - M).det()
assert sp.expand(det - chi) == 0
assert sp.expand(det - t**3 * (t - 1) * (t + 1)**2 * P) == 0
\end{verbatim}
\vspace{5pt}
\hrule
\endgroup
\medskip

\step{Output}
The three lines give the minimum entry of $M^7$, the expanded
characteristic polynomial and its factorization, respectively.
\par\smallskip
\begingroup
\small
\begin{verbatim}
Minimum entry of M^7 = 1
chi(t) = t**10 - 3*t**8 - 2*t**7 + 2*t**6 + 3*t**5 - t**3
Factorization = t**3*(t - 1)*(t + 1)**2*(t**4 - t**3 - t**2 - t + 1)
\end{verbatim}
\endgroup
\smallskip
\noindent The minimum entry is $1$, so every letter occurs at least once in
$\tau^7(x)$ for each of the ten input letters $x$.

\section*{Acknowledgments}
We used Claude (Fable 5.2) and ChatGPT (6.3 Astra) to prepare our paper. Although the idea and basic mathematical content of this paper were prepared by the authors, Claude and ChatGPT were very helpful in improving the proofs and presentation of the paper.

\end{document}